\documentclass[12pt,twoside]{amsart}

\usepackage{amssymb,amsmath,amsthm,latexsym}
\usepackage{amsfonts}
  \usepackage{amsfonts}
\usepackage{graphicx}
\usepackage{hyperref}

\usepackage{graphicx}
\usepackage{amssymb,amsthm,amsmath}

\newcommand{\N}{\mathbb N}
\newcommand{\Ap}{\operatorname{Ap}}
\newcommand{\gcdop}{\operatorname{gcd}}

\newcommand{\Astar}{A^{*}}
\newcommand{\AMS}{A_{\mathrm{MS}}}
\newcommand{\ACN}{A_{\mathrm{CN}}}
\newcommand{\floor}[1]{\left\lfloor #1\right\rfloor}
\newcommand{\ceil}[1]{\left\lceil #1\right\rceil}
\newcommand{\binomtwo}[1]{\frac{#1(#1-1)}{2}}

\newtheorem{theorem}{Theorem}[section]

\newtheorem{corollary}[theorem] {Corollary}

\newtheorem{example}[theorem]{Example}
\newtheorem{lemma} [theorem]{Lemma}

\newtheorem{remark}[theorem]{Remark}

\usepackage{enumerate}

\vspace{5cm}

\begin{document}

\title[Wilf's Conjecture]{Wilf's Conjecture Revisited: Ap\'ery-Set Criteria and Further Sufficient Conditions}

\author[Tapas Chatterjee]{Tapas Chatterjee}
\address{Department of Mathematics,\\Indian Institute of Technology Ropar, Punjab, India.}
\email{tapasc@iitrpr.ac.in}

\author{Sagar Mandal}
\address{Department of Mathematics,\\Indian Institute of Technology Ropar, Punjab, India.}
\email{sagar.25maz0008@iitrpr.ac.in, sagarmandal31415@gmail.com}

\author{Mohan}
\address{School of Engineering and Technology\\Vivekananda Institute of Professional Studies - Technical Campus\\AU-Block (Outer Ring Road), Pitampura, Delhi - 110034, India}
\email{mohan98math@gmail.com}

	
	
	
\maketitle
    
\begin{abstract}
Wilf's conjecture is a long standing open problem relating the largest gap, the number of gaps, and the number of minimal generators of a numerical semigroup. Let \(S\) be a numerical semigroup with multiplicity \(a_1\), second minimal generator \(a_2\), embedding dimension \(d\), and put \(\rho=\lceil a_1/d\rceil\), and assume \(\rho\ge3\).
In this paper, we prove that $S$ satisfies Wilf's conjecture whenever
$$a_1\geq \frac{\rho(\rho^2-1)(\rho^2-2)}{2(\rho-2)},$$
provided $a_1/\gcd(a_1,a_2)\ge\rho$ (in particular, if $\gcd(a_1,a_2)=1$ or every prime divisor of $a_1$ is at least $\rho$). This threshold is asymptotic to $\frac{1}{2}\rho^4$, which improves the earlier thresholds of Moscariello--Sammartano and the first author--Narula, both asymptotic to $\frac{9}{8}\rho^4$.
In addition, we isolate the underlying argument in a criterion involving only the first $\rho-1$ Ap\'ery quotients. This criterion has no arithmetic hypothesis, and it leads to sharper bounds when $a_2$ is large or close to a multiple of $a_1$. We also give a criterion using an arbitrary element of $S$, and a condition in terms of the generator $a_\rho$.
\end{abstract}
\maketitle
\section{Introduction}
A numerical semigroup is a cofinite submonoid $S$ of $(\N,+)$ containing $0$. It has a unique minimal system of generators
\[
S=\langle a_1<a_2<\cdots<a_d\rangle.
\]
The integer $a_1$ is the multiplicity and $d$ is the embedding dimension of $S$. We denote the Frobenius number and genus by
\[
F=\max(\N\setminus S),\qquad g=|\N\setminus S|.
\]
In 1978, Wilf \cite{Wilf1978} asked whether every numerical semigroup satisfies
\begin{equation}\label{eq:wilf}
d(F+1-g)\geq F+1.
\end{equation}
Since $F+1-g=|S\cap[0,F]|$, the inequality (\ref{eq:wilf}) says that at least a proportion $1/d$ of the integers in $[0,F]$ belong to $S$. This question, known as Wilf's conjecture, remains open in general. For background and the history of the problem, see Delgado \cite{DelgadoSurvey}, and \cite{Delgado18} for the related approach through the Eliahou number. The conjecture has been verified computationally for all semigroups of genus at most $100$ \cite{DEF}, and for all numerical semigroups of multiplicity at most $18$ by means of the Kunz polyhedron \cite{BGOW}.

Several cases are known. In particular, \eqref{eq:wilf} holds for embedding dimension at most three \cite{FGH}, and for $d$ close to $a_1$ \cite{DobbsMatthews} and, more generally, for $d\geq a_1/2$ \cite{SammartanoLarge}. Eliahou \cite{EliahouGraph} proved the stronger range $d\geq a_1/3$ , thus the case
\[
\rho:=\left\lceil\frac{a_1}{d}\right\rceil\leq3
\]
is already settled. In \cite{EliahouMacaulay}, he also proved the conjecture whenever $F+1\leq 3a_1$; semigroups with this property form a very large subtree of the tree of all numerical semigroups \cite{EF20}. D'Anna and Moscariello \cite{DM23} obtained bounds for the invariants of a numerical semigroup in terms of $d$ and $|S\cap[0,F]|$, including $F+1\le d\,|S\cap[0,F]|^2$. The results below are therefore of principal interest when $\rho\geq4$.
Let $\Ap(S,a_1)=\{0=\omega_0<\omega_1<\cdots<\omega_{a_1-1}\}$ be the Ap\'ery set of $S$ with respect to $a_1$, i.e.\ the set of the least elements of $S$ in the $a_1$ residue classes modulo $a_1$ (details in Section~\ref{sec:prelim}). We call $f_i=\lfloor\omega_i/a_1\rfloor$ the Ap\'ery quotients.

For $\rho\geq3$, Moscariello and Sammartano \cite{MS} proved the following result.

\begin{theorem}[Moscariello--Sammartano \cite{MS}]\label{thm:MS}
Suppose every prime divisor of $a_1$ is at least $\rho$ and
\[
a_1\geq \AMS(\rho):=
\frac{\rho(3\rho^2-\rho-4)(3\rho^2-\rho-2)}{8(\rho-2)}.
\]
Then $S$ satisfies Wilf's inequality.
\end{theorem}

Recently, the first author, together with Narula, \cite{CN} replaced the prime-divisor assumption by a coprimality condition, and consequently obtained the following result.

\begin{theorem}[Chatterjee--Narula \cite{CN}]\label{thm:CN}
Suppose $\gcdop(a_1,a_2)=1$ and
\[
a_1\geq \ACN(\rho):=
\frac{\rho(3\rho^2-\rho-6)(3\rho^2-\rho-8)}{8(\rho-2)}.
\]
Then $S$ satisfies Wilf's inequality.
\end{theorem}
Note that both thresholds can be expressed in the form
\(\frac{\rho}{\rho-2}\binom{y}{2}\), with
$$
 y_{\mathrm{MS}}=\frac{3\rho^2-\rho-2}{2},$$
$$ y_{\mathrm{CN}}=\frac{3\rho^2-\rho-6}{2}.
$$
Our first result shows that one may take \(y=\rho^2-1\) and it improves both previous thresholds. It is formulated under the single arithmetic hypothesis $a_1/\gcd(a_1,a_2)\ge\rho$, which covers the hypotheses of both \cite{MS} and \cite{CN} (Lemma~\ref{lem:t}).

\begin{theorem}\label{thm:main}
Let $S=\langle a_1<a_2<\cdots<a_d\rangle$ be a numerical semigroup and let
$\rho=\lceil a_1/d\rceil\geq3$. Assume that
\[
t:=\frac{a_1}{\gcdop(a_1,a_2)}\ \ge\ \rho.
\]
This holds in particular if at least one of the following is satisfied:
\begin{enumerate}
\item[\upshape(i)] $\gcdop(a_1,a_2)=1$,
\item[\upshape(ii)] every prime divisor of $a_1$ is at least $\rho$.
\end{enumerate}
If
\begin{equation}\label{eq:Astar}
a_1\geq \Astar(\rho):=
\frac{\rho(\rho^2-1)(\rho^2-2)}{2(\rho-2)},
\end{equation}
then $S$ satisfies Wilf's inequality.
\end{theorem}

The threshold $\Astar(\rho)$ is asymptotic to $\frac12\rho^4$, whereas both earlier thresholds are asymptotic to $\frac98\rho^4$. Thus
\[
\lim_{\rho \rightarrow \infty} \frac{\Astar(\rho)}{\ACN(\rho)}=\frac{4}{9}.
\]
One can check that $\Astar(\rho)<\ACN(\rho)<\AMS(\rho)$ for every $\rho\ge3$. A comparison of the values of $\AMS(\rho)$, $\ACN(\rho)$, and $\Astar(\rho)$ for selected values of $\rho$ is presented in Table \ref{table1}.
\begin{table}[ht]
\centering
\small

\setlength{\tabcolsep}{8pt}
\renewcommand{\arraystretch}{1.2}
\begin{tabular}{|r|r|r|r|r|}
\hline
$\rho$ & $\AMS(\rho)$ & $\ACN(\rho)$ & $\Astar(\rho)$
& $\Astar/\ACN$\\
\hline
4  & 420       & 342       & 210       & 0.614\\ \hline
5  & 935       & 826.67    & 460       & 0.556\\ \hline
6  & 1837.5    & 1692      & 892.5     & 0.527\\ \hline
7  & 3284.4    & 3095.4    & 1579.2    & 0.510\\ \hline
8  & 5460      & 5221.33   & 2604      & 0.499\\ \hline
9  & 8575.71   & 8281.29   & 4062.86   & 0.491\\ \hline
11 & 18608.33  & 18184.22  & 8726.67   & 0.480\\ \hline
13 & 35614.09  & 35036.18  & 16578.55  & 0.473\\ \hline
29 & 833089.44 & 830416.07 & 378482.22 & 0.456\\
\hline
\end{tabular}\vspace{10pt}
\caption{Selected quartic thresholds on $a_1$ (values rounded).}\label{table1}
\end{table}

In the proof of Theorem~\ref{thm:main}, the arithmetic hypotheses play a very limited role: they are used only to bound the sum of the first $\rho-1$ Ap\'ery quotients,
\begin{equation}\label{eq:Phi}
\Phi(S):=\sum_{i=1}^{\rho-1}f_i ,
\end{equation}
where $f_i=\lfloor \omega_i/a_1\rfloor$. Everything else is unconditional. We therefore state the argument as a criterion in which $\Phi(S)$ appears explicitly. This separates the arithmetic part of the problem, i.e., estimating $\Phi(S)$, from the combinatorial part, and it is the point of view from which all further results of the paper are derived.

\begin{theorem}\label{thm:criterion}
Let $S=\langle a_1<a_2<\cdots<a_d\rangle$ be a numerical semigroup with $\rho=\lceil a_1/d\rceil\geq3$, and let $y\geq\rho$ be an integer. If
\begin{align}
a_1-d&\geq\binomtwo{y}+1,\label{eq:criterion-a}\\
f_1(y-\rho+1)&\geq\Phi(S)+\rho-1,\label{eq:criterion-b}
\end{align}
then $S$ satisfies Wilf's conjecture. Equivalently, put
\[
y_S:=\rho-1+\ceil{\frac{\Phi(S)+\rho-1}{f_1}}.
\]
Then Wilf's conjecture holds whenever
\[
a_1-d\geq\binomtwo{y_S}+1.
\]
\end{theorem}

Condition \eqref{eq:criterion-a} says that the multiplicity is large compared with $y$, and condition \eqref{eq:criterion-b} says that $y$ is large compared with the first $\rho-1$ Ap\'ery quotients. Since $\Phi(S)$ is bounded above in terms of $a_1$, $a_2$ and $\rho$ in many situations, Theorem~\ref{thm:criterion} converts any good bound for $\Phi(S)$ into a Wilf-type threshold.
\begin{remark}[Thresholds on $a_1$]\label{rem:a1thr}
Condition \eqref{eq:criterion-a} is a condition on $a_1-d$. Since $\rho=\lceil a_1/d\rceil$ gives $a_1\ge(\rho-1)d+1$ and $d\ge a_1/\rho$, we have
\begin{equation}\label{eq:a1-d-intro}
a_1-d\ \ge\ (\rho-2)d+1\ \ge\ \frac{\rho-2}{\rho}\,a_1+1 .
\end{equation}
Hence \eqref{eq:criterion-a} holds as soon as
\[
a_1\ \ge\ \frac{\rho}{\rho-2}\binomtwo{y}.
\]
All thresholds on $a_1$ quoted in this paper (for instance $\Astar(\rho)$, which is this quantity for $y=\rho^2-1$) are obtained from a value of $y$ in this way.
\end{remark}

\begin{remark}[Where the order $\rho^4$ comes from]\label{rem:quartic}
The proof of Theorem~\ref{thm:criterion} discards all layers $y<i\le N-1$ and uses the crude bound $R\le a_1$. The order $\rho^4$ arises because $\Phi(S)\lesssim\frac12 f_1\rho^2$ forces $y\gtrsim\rho^2$ in \eqref{eq:criterion-b}, while the counting lemma (Lemma~\ref{lem:MScount}) requires $a_1\gtrsim\frac12y^2$. Consequently an improvement of the order requires a better bound for $\Phi(S)$ (as in Corollary~\ref{cor:arho}), not a change of the combinatorial part.
\end{remark}
From now on, $S=\langle a_1<\cdots<a_d\rangle$ is a numerical semigroup with $\rho=\lceil a_1/d\rceil\ge3$, and $f_i=\lfloor\omega_i/a_1\rfloor$ are its Ap\'ery quotients, as in Theorem~\ref{thm:criterion}.

The Ap\'ery quotients $f_i$ with $i<\rho$ can be controlled through the multiples of $a_2$, as long as $a_2,2a_2,\dots,(\rho-1)a_2$ are pairwise incongruent and nonzero modulo $a_1$. This happens exactly when $t\ge\rho$, the hypothesis of Theorem~\ref{thm:main}. The next corollary keeps this hypothesis but uses the exact value of the quotient bound, which gives better thresholds when $a_2$ is large or close to a multiple of $a_1$.
\begin{corollary}[A single arithmetic hypothesis]\label{cor:single}
Let
\[
t:=\frac{a_1}{\gcdop(a_1,a_2)},\qquad
r:=a_2-f_1a_1,\qquad
\sigma:=\sum_{i=1}^{\rho-1}\floor{\frac{ir}{a_1}}.
\]
If $t\geq\rho$, then Wilf's conjecture holds whenever
\[
a_1-d\geq\binomtwo{y}+1,
\]
where
\begin{equation}\label{eq:y-single}
y=\rho-1+\ceil{\frac{\rho(\rho-1)}{2}+\frac{\sigma+\rho-1}{f_1}}.
\end{equation}
By Remark~\ref{rem:a1thr}, it holds in particular whenever $a_1\ge\frac{\rho}{\rho-2}\binom y2$ with this $y$. Under the standing assumption $t\ge\rho$:
\begin{enumerate}
\item[\upshape(a)] Since $\sigma\leq\frac12(\rho-1)(\rho-2)$, one may take $y=\rho^2-1$. Thus Theorem \ref{thm:main} remains valid under the single hypothesis $t\geq\rho$.
\item[\upshape(b)] If $f_1\ge2$ (equivalently $a_2>2a_1$, as $a_2$ is not a multiple of $a_1$), one may take
\[
y=\rho-1+\ceil{\frac{3\rho(\rho-1)}{4}}.
\]
More generally,
\[
y\leq\rho-1+\ceil{\frac{\rho(\rho-1)}{2}+
\frac{\rho(\rho-1)}{2f_1}}.
\]
\item[\upshape(c)] If $(\rho-1)r<a_1$, then $t\geq\rho$ automatically, $\sigma=0$, and one may take
\[
y=\rho-1+\frac{\rho(\rho-1)}{2}+\ceil{\frac{\rho-1}{f_1}}
\leq\frac{(\rho-1)(\rho+4)}{2}.
\]
\end{enumerate}
\end{corollary}

\begin{remark}
Since $\sigma+\rho-1\le\frac12\rho(\rho-1)$, \eqref{eq:y-single} gives $y\le(1+\frac1{f_1})\frac{\rho(\rho-1)}2+\rho$. Hence, for fixed $f_1$ and under the sole hypothesis $t\ge\rho$, the sufficient threshold $\frac{\rho}{\rho-2}\binom y2$ obtained from this value of $y$ is asymptotically at most
\[
\frac18\Bigl(1+\frac1{f_1}\Bigr)^2\rho^4 .
\]
This is $\frac12\rho^4$ for $f_1=1$, $\frac9{32}\rho^4$ for $f_1=2$, and tends to $\frac18\rho^4$ as $f_1\to\infty$.
\end{remark}

Numerical semigroups with large second generator have also been studied by Spirito \cite{Spirito}, under a different hypothesis on $a_2$ expressed through the Frobenius number (see \cite{Spirito} for the precise statement). The regime $f_1\to\infty$ above is also a large-$a_2$ regime, but the hypotheses are of a different nature and we do not attempt a systematic comparison here.

The following example shows that the hypothesis $t\geq\rho$ is genuinely weaker than the two alternatives in Theorem~\ref{thm:main}.

\begin{example}\label{ex:strict}
Let $a_1=2p$, where $p\geq\rho$ is prime, and let $a_2$ be even. Then $p\nmid a_2$ (otherwise $a_1\mid a_2$), so $\gcdop(a_1,a_2)=2$. The coprimality condition fails, and the prime-divisor condition fails because $2<\rho$, whereas $t=p\geq\rho$.

A concrete instance is $S=\langle 214,216,429,430,\dots,488\rangle$. Elements such as $430=214+216$ are redundant, and the embedding dimension is $d=60$. Thus $\rho=4$, $a_1=214\ge\Astar(4)=210$, $\gcdop(a_1,a_2)=2$ and $t=107\ge\rho$. By Theorem~\ref{thm:main} (equivalently Corollary~\ref{cor:single}(a)), $S$ satisfies Wilf's inequality, although neither (i) nor (ii) holds.
\end{example}

One may ask whether any arithmetic condition is needed at all. Theorem~\ref{thm:criterion} only requires \emph{some} element of $S$ that controls the first $\rho-1$ Ap\'ery quotients. An element coprime to $a_1$ always exists (for instance the Ap\'ery element in the class of $1$ modulo $a_1$), but the resulting bound depends on the size of that element, which is not controlled by $a_1$ and $\rho$. The result is therefore a criterion rather than a threshold.

\begin{corollary}[An arbitrary element of $S$]\label{cor:unit}
Let $u\in S$ satisfy $a_1/\gcdop(a_1,u)\ge\rho$, and put $\beta=\floor{u/a_1}$. For example, any $u$ with $\gcdop(u,a_1)=1$ qualifies, such as the Ap\'ery element in the residue class of $1$ modulo $a_1$. Wilf's conjecture holds if
\[
a_1-d\geq\binomtwo{y}+1,\qquad
y=\rho-1+\ceil{\frac{(\beta+1)\rho(\rho-1)}{2f_1}}.
\]
\end{corollary}

\begin{remark}\label{rem:unit}
Taking $u=a_2$ recovers Corollary~\ref{cor:single}, but with the cruder bound $\lfloor iu/a_1\rfloor\le i\beta+i-1$ in place of the exact value of $\sigma$. The hypothesis on $a_1-d$ forces a quantitative restriction on $\beta$. Indeed $\binomtwo{y}+1\le a_1-d<a_1$ gives $(y-1)^2<y(y-1)<2a_1$, i.e.\ $y<1+\sqrt{2a_1}$, while $y\ge\rho-1+\frac{(\beta+1)\rho(\rho-1)}{2f_1}$. Therefore the hypothesis of Corollary~\ref{cor:unit} can hold only if
\[
\beta+1\ <\ \frac{2f_1\,(\sqrt{2a_1}-1)}{\rho(\rho-1)} .
\]
For the Ap\'ery element $u$ in the class of $1$ one only knows $\beta\le Q+1$ (where $F+1=Qa_1+R$), and $Q$ is in general not bounded in terms of $a_1$ and $\rho$; so the corollary is useful only when $u$ is moderate.
\end{remark}

A different way to bound $\Phi(S)$ uses the generators themselves: if $d\ge\rho$, the elements $a_2,\dots,a_\rho$ are $\rho-1$ distinct Ap\'ery elements, so $\omega_{\rho-1}\leq a_\rho$. When $a_\rho$ is small the resulting threshold drops from order $\rho^4$ to order $\rho^2$.

\begin{corollary}[A criterion involving $a_\rho$]\label{cor:arho}
Assume $d\ge\rho$ and let $k=\floor{a_\rho/a_1}$. Wilf's conjecture holds if
\[
a_1-d\geq\binomtwo{y}+1,\qquad
y=\rho-1+\ceil{\frac{(\rho-1)(k+1)}{f_1}}.
\]
In particular, if $a_\rho<2a_1$ (equivalently, if at least $\rho-1$ minimal generators lie in $(a_1,2a_1)$, this forces $d\ge\rho$), then Wilf's conjecture holds whenever
\[
a_1-d\geq\frac{(3\rho-3)(3\rho-4)}{2}+1.
\]
If, in addition to $a_\rho<2a_1$, one has
\[
a_1\geq
\frac{\rho(3\rho-3)(3\rho-4)}{2(\rho-2)}
\sim\frac92\rho^2,
\]
then the previous condition holds, and hence Wilf's conjecture holds.
\end{corollary}

The corollaries give regimes that are not captured by a single quartic threshold. Their leading orders are the following.here the thresholds on $a_1$ are $\frac{\rho}{\rho-2}\binom y2$ (Remark~\ref{rem:a1thr}) with the indicated $y$, and "Extra hypothesis" is understood in addition to $t\ge\rho$ where applicable.
\begingroup
\footnotesize
\setlength{\arraycolsep}{3pt}
\renewcommand{\arraystretch}{1.5}
\[
\begin{array}{|c|c|c|c|}
\hline
\textbf{Result} & \textbf{Extra hypothesis} & \textbf{Value of } y & \textbf{Leading threshold}\\
\hline
\text{Theorem~\ref{thm:main} / Cor.~\ref{cor:single}(a)}
& t\ge\rho & \rho^2-1 & \frac{1}{2}\rho^4\\
\hline
\text{Cor.~\ref{cor:single}(b)}
& t\ge\rho,\ f_1\ge2\ (a_2>2a_1) & \rho-1+\lceil\tfrac34\rho(\rho-1)\rceil & \frac{9}{32}\rho^4\\
\hline
\text{Cor.~\ref{cor:single}(c)}
& (\rho-1)r<a_1 & \le\tfrac12(\rho-1)(\rho+4) & \frac{1}{8}\rho^4\\
\hline
\text{Cor.~\ref{cor:arho}}
& a_\rho<2a_1 & 3\rho-3 & \frac{9}{2}\rho^2\\
\hline
\end{array}
\]
\endgroup

These are sufficient bounds, they are not asserted to be optimal.

\begin{remark}
Criteria based on the number of minimal generators in the first layer $S\cap(a_1,2a_1)$ are already known. Put $k_1=|S\cap(a_1,2a_1)|$. Delgado--Kumar--Marion \cite{DKM} prove that $k_1\ge\sqrt{2a_1}$ suffices. The preprint of Yang and Zhang \cite{YZ} proves that $d(k_1+2)\ge 2a_1$ suffices, which implies the former since $d\ge k_1+1$. Since $a_1/d\le\rho$, the criterion of \cite{YZ} applies whenever $k_1\ge2\rho-2$. The case $a_\rho<2a_1$ of Corollary~\ref{cor:arho} means $k_1\ge\rho-1$. Corollary~\ref{cor:arho} is therefore of interest when $\rho-1\le k_1<2a_1/d-2$, at the cost of the lower bound on $a_1-d$.
\end{remark}

The following numerical example illustrates Corollary~\ref{cor:arho}.

\begin{example}\label{ex:numeric}
Take $a_1=1000$ and $d=100$, so that $\rho=10$. Eliahou's bound $d\geq a_1/3$ does not apply. The threshold $\Astar(10)=6063.75$ in Theorem \ref{thm:main} exceeds $a_1$, so Theorem \ref{thm:main} gives no information here. Corollary \ref{cor:arho}, on the other hand, applies as soon as $a_\rho<2a_1$, that is, as soon as at least $\rho-1=9$ minimal generators lie in $(a_1,2a_1)$, because then
$a_1-d=900\geq\binomtwo{27}+1=352$. The criterion of Yang--Zhang \cite{YZ} requires $k_1\ge2a_1/d-2=18$, and that of Delgado--Kumar--Marion \cite{DKM} requires $k_1\ge\sqrt{2000}\approx44.7$. Hence the cases $9\le k_1\le17$ are covered by Corollary~\ref{cor:arho} but not by the criteria of \cite{DKM,YZ} (as stated there).
\end{example}

\section{Ap\'ery sets and technical lemmas}\label{sec:prelim}
In this section we collect the tools used in the proofs. Throughout, let $S=\langle a_1<a_2<\cdots<a_d\rangle\ne\N$ be minimally generated (so $d\ge2$), put $N=a_1-1$, and let
\[
\Ap(S,a_1)=\{0=\omega_0<\omega_1<\cdots<\omega_N\}
\]
be the Ap\'ery set of $S$ with respect to $a_1$. It contains exactly one element of each residue class modulo $a_1$, namely the least element of $S$ in that class. Write
\[
\omega_i=a_1f_i+r_i,\qquad
f_i=\floor{\frac{\omega_i}{a_1}},\quad 0\leq r_i<a_1 .
\]
The residues $r_i$ are pairwise distinct, and
\[
f_0\leq f_1\leq\cdots\leq f_N .
\]
We call the $f_i$ the Ap\'ery quotients. The identity $F=\omega_N-a_1$ is due to Selmer \cite{Selmer}. The genus formula below is its elementary counterpart: the gaps in the residue class of $\omega_i$ are $r_i,\,r_i+a_1,\dots,r_i+(f_i-1)a_1$, so there are exactly $f_i$ of them. It is equivalent to Selmer's formula $g=\frac1{a_1}\sum_{i}\omega_i-\frac{a_1-1}2$, because $\sum_i r_i=0+1+\dots+(a_1-1)$. Thus
\begin{equation}\label{eq:selmer}
F=\omega_N-a_1,\qquad g=\sum_{i=1}^N f_i .
\end{equation}
Since $F$ is not a multiple of $a_1$, we may write
\begin{equation}\label{eq:FQR}
F+1=Qa_1+R,\qquad Q\in\N,\quad 2\leq R\leq a_1 .
\end{equation}
For $k\in\N$ put
\[
I_k=[ka_1,(k+1)a_1-1],\qquad
n_k=|S\cap[0,F]\cap I_k| .
\]
Then $F\in I_Q$ and $n_Q\geq1$, because $Qa_1\in S\cap[Qa_1,F]$.

We begin with the elementary facts about Ap\'ery sets that will be used frequently.

\begin{lemma}\label{lem:basic}
The following statements hold.
\begin{enumerate}
\item[\upshape(a)] If $w\in\Ap(S,a_1)$ and $w=u+v$ with $u,v\in S$, then $u,v\in\Ap(S,a_1)$.
\item[\upshape(b)] $a_2,\ldots,a_d\in\Ap(S,a_1)$, and $\omega_1=a_2$.
\item[\upshape(c)] Every nonzero $w\in\Ap(S,a_1)\setminus\{a_2,\ldots,a_d\}$ is a sum of two nonzero elements of $\Ap(S,a_1)$.
\item[\upshape(d)] $f_N=Q+1$ and $r_N=R-1$.
\end{enumerate}
\end{lemma}

\begin{proof}
For (a), if $u-a_1\in S$, then $w-a_1=(u-a_1)+v\in S$, a contradiction, the same argument applies to $v$. For (b), minimality of the generating set gives $a_i-a_1\notin S$ for $i\geq2$. Every element of $S$ smaller than $a_2$ is a multiple of $a_1$, so $a_2$ is the least nonzero Ap\'ery element. For (c), a nonzero element of $S$ that is not a minimal generator is a sum of at least two generators, so we may write a nonminimal Ap\'ery element as $w=a_i+s$ with $s\in S\setminus\{0\}$. Necessarily $i\ne1$, since $w-a_1\notin S$, and (a) applies. Finally,
\[
\omega_N=F+a_1=(Q+1)a_1+(R-1),
\]
which proves (d).
\end{proof}

Wilf's inequality asks for a lower bound on $|S\cap[0,F]|$. The next lemma computes this cardinality \emph{layer by layer}: in the residue class of $\omega_i$ the elements of $S$ are exactly $\omega_i,\omega_i+a_1,\omega_i+2a_1,\dots$, so the number of them below $Qa_1$ is determined by $f_i$ alone. This turns Wilf's inequality into a statement about the Ap\'ery quotients.

\begin{lemma}\label{lem:delta}
With the above notation,
\[
|S\cap[0,F]|=\sum_{i=0}^{N-1}(Q-f_i)^++n_Q,
\qquad x^+:=\max\{x,0\}.
\]
Consequently, $S$ satisfies Wilf's inequality if and only if
\begin{equation}\label{eq:delta}
\Delta:=
d\left(\sum_{i=0}^{N-1}(Q-f_i)^++n_Q\right)-(Qa_1+R)\geq0 .
\end{equation}
\end{lemma}

\begin{proof}
In the residue class represented by $\omega_i$, exactly $(Q-f_i)^+$ of the elements $\omega_i+ja_1$, where $j\ge0$, lie in $[0,Qa_1)$. Hence
\[
|S\cap[0,Qa_1)|=\sum_{i=0}^N(Q-f_i)^+ .
\]
The term $i=N$ vanishes because $f_N=Q+1$. Adding the $n_Q$ elements in $[Qa_1,F]$ gives the first identity. The second assertion follows from $F+1-g=|S\cap[0,F]|$ and $F+1=Qa_1+R$.
\end{proof}

To bound $\Delta$ from below we must show that enough of the quotients $f_i$ are small compared with $Q$. The key input is the following counting lemma of Moscariello and Sammartano, it guarantees that if the multiplicity is large compared with $y$, then the largest Ap\'ery element $\omega_N$ dominates $\omega_y+\omega_1$, so that the first $y$ layers all lie below $Qa_1$ with a margin of at least $f_1$. For completeness we include a short proof.

\begin{lemma}[{\cite[Lemma~3]{MS}}, see also \cite{CN}]\label{lem:MScount}
Let $y\geq2$ be an integer and suppose
\begin{equation}\label{eq:ycondition}
a_1-d\geq\binomtwo{y}+1 .
\end{equation}
Then $y\leq N-1$ and
\[
\omega_N\geq\omega_y+\omega_1 .
\]
In particular, $f_N\geq f_y+f_1$.
\end{lemma}

\begin{proof}
Since $d\ge2$, we have $N-1=a_1-2\ge d+\binomtwo{y}-1\ge\binomtwo{y}+1\ge y$, where the last inequality is $(y-1)(y-2)\ge0$. So $\omega_y$ is defined and $y\le N-1$.

Suppose $\omega_N<\omega_y+\omega_1$. By Lemma~\ref{lem:basic}(b),(c), each of the $a_1-d$ nonzero Ap\'ery elements that are not generators equals $\omega_i+\omega_j$ with $1\le i\le j\le N$. If $j\ge y$, then $\omega_i+\omega_j\ge\omega_1+\omega_y>\omega_N$, which is impossible for an element of $\Ap(S,a_1)$. Hence $j\le y-1$, and each such element is determined by a pair $1\le i\le j\le y-1$. There are at most $\binom{y}{2}$ such pairs, so $a_1-d\le\binomtwo{y}$, contradicting \eqref{eq:ycondition}. Therefore $\omega_N\ge\omega_y+\omega_1$, and taking integer parts, $f_N\ge\lfloor(\omega_y+\omega_1)/a_1\rfloor\ge f_y+f_1$.
\end{proof}

The inequality $f_N\geq f_y+f_1$ is the source of the margin $Q-f_i\geq f_1-1$ for $i\leq y$. The margin is $f_1$ when the inequality is strict, the borderline case $f_N=f_y+f_1$ requires a separate count of the elements of $S$ in the last layer $I_Q$, which the next lemma provides.

\begin{lemma}\label{lem:nQ}
Let $1\leq z\leq y$, with $y\geq2$, and suppose \eqref{eq:ycondition} holds and
$f_N=f_z+f_1$. Then
\[
n_Q\geq
\begin{cases}
y-z+3,&z\geq2,\\
y+1,&z=1.
\end{cases}
\]
\end{lemma}

\begin{proof}
By Lemma~\ref{lem:MScount} and monotonicity,
\[
f_N\geq f_y+f_1\geq f_z+f_1=f_N .
\]
Thus $f_j=f_z=:q$ for every $z\leq j\leq y$, and $Q+1=f_N=q+f_1$. Notice that $q\geq f_1\geq1$.

For $z\leq j\leq y$, Lemma~\ref{lem:MScount} gives $\omega_j+\omega_1\leq\omega_y+\omega_1\leq\omega_N$. Comparing quotient--remainder expressions yields
\[
(q+f_1)a_1+r_j+r_1\leq(Q+1)a_1+R-1,
\]
so $r_j+r_1\leq R-1$. Since $r_j,r_1\geq1$, both are at most $R-2$.

The following elements of $S$ therefore lie in $[Qa_1,F]$:
\[
Qa_1,\qquad \omega_j+(Q-q)a_1=Qa_1+r_j\quad(z\leq j\leq y),
\]
and
\[
\omega_1+(Q-f_1)a_1=Qa_1+r_1 .
\]
Here $Q-q=f_1-1\geq0$ and $Q-f_1=q-1\geq0$. If $z\geq2$, their residues $0,r_z,\ldots,r_y,r_1$ are distinct, giving $y-z+3$ elements. If $z=1$, the last element duplicates the $j=1$ element, giving $y+1$ elements.
\end{proof}

We can now combine the two cases into a single estimate. This is the combinatorial heart of the paper: it says that the layers with index $\rho\leq i\leq y$, together with the last layer $I_Q$, contribute at least $f_1$ elements per index plus one.

\begin{lemma}\label{lem:VnQ}
Let $3\le\rho\le y$, suppose \eqref{eq:ycondition} holds, and put
\[
V:=\sum_{i=\rho}^{y}(Q-f_i)^+ .
\]
Then
\begin{equation}\label{eq:VnQ}
V+n_Q\geq(y-\rho+1)f_1+1 .
\end{equation}
\end{lemma}

\begin{proof}
By Lemmas~\ref{lem:basic}(d) and \ref{lem:MScount}, $Q+1=f_N\geq f_y+f_1$.

\emph{Case 1: $f_N>f_y+f_1$.} Then $Q-f_i\geq Q-f_y\geq f_1$ for all $i\leq y$, so $V\geq(y-\rho+1)f_1$, and $n_Q\geq1$. This gives \eqref{eq:VnQ}.

\emph{Case 2: $f_N=f_y+f_1$.} Let $z':=\min\{i\geq1:f_i=f_y\}$, so that $z'\leq y$ and $f_N=f_{z'}+f_1$. For $\rho\leq i\leq y$ we have $Q-f_i\geq f_1$ if $i<z'$, and $Q-f_i=f_1-1$ if $i\geq z'$. By Lemma~\ref{lem:nQ} applied with $z'$ in place of $z$:
\begin{itemize}
\item if $z'\geq\rho$, then $n_Q\geq y-z'+3$ and $V\geq(y-\rho+1)(f_1-1)+(z'-\rho)$,
\item if $z'<\rho$, then $n_Q\geq y-z'+2\geq y-\rho+3$ and $V\geq(y-\rho+1)(f_1-1)$.
\end{itemize}
In either subcase $V+n_Q\geq(y-\rho+1)f_1+2$, which is stronger than \eqref{eq:VnQ}.
\end{proof}

It remains to bound $\Phi(S)$. This is the only place where arithmetic enters. The idea is that if $b\in S$ and the multiples $b,2b,\dots,xb$ are pairwise incongruent and nonzero modulo $a_1$, then they give $x$ distinct nonzero Ap\'ery classes, each represented by an element at most $xb$, so the $x$-th nonzero Ap\'ery element cannot exceed $xb$.

\begin{lemma}\label{lem:general-b}
Let $b\in S$ and suppose $a_1/\gcdop(a_1,b)\geq\rho$. Then, for $1\leq x\leq\rho-1$,
\[
f_x\leq\floor{\frac{xb}{a_1}} .
\]
In particular,
\[
\Phi(S)\leq\sum_{i=1}^{\rho-1}\floor{\frac{ib}{a_1}} .
\]
\end{lemma}

\begin{proof}
Put $t_b:=a_1/\gcdop(a_1,b)\geq\rho$. For $1\leq j\leq\rho-1$ we have $a_1\nmid jb$, since $t_b\mid j$ would force $j\ge\rho$. Moreover, if $jb\equiv ib\pmod{a_1}$ with $1\leq i<j\leq x$, then $t_b\mid(j-i)$ with $1\leq j-i<\rho$, which is impossible. Hence $b,2b,\ldots,xb$ lie in $x$ distinct nonzero residue classes modulo $a_1$. The Ap\'ery elements of these classes are distinct, nonzero, and at most $xb$, since $jb\in S$. Therefore $\omega_x\leq xb$, which gives the asserted inequality after taking integer parts.
\end{proof}

The two hypotheses of Theorem~\ref{thm:main} both feed into Lemma~\ref{lem:general-b} through $b=a_2$.

\begin{lemma}\label{lem:t}
Let $t=a_1/\gcdop(a_1,a_2)$. If $\gcdop(a_1,a_2)=1$, or if every prime divisor of $a_1$ is at least $\rho$, then $t\geq\rho$.
\end{lemma}

\begin{proof}
If $\gcdop(a_1,a_2)=1$, then $t=a_1\geq\rho$, because $\rho=\lceil a_1/d\rceil\leq a_1$. Suppose now that every prime divisor of $a_1$ is at least $\rho$. Since $a_2$ is not a multiple of $a_1$, we have $t>1$. Every prime divisor of $t$ divides $a_1$, so it is at least $\rho$, and hence $t\geq\rho$.
\end{proof}

\section{Proofs of the main results}\label{sec:proofs}

We start with Theorem~\ref{thm:criterion}, from which the results of the introduction follow. The proof combines the layer-by-layer formula for $\Delta$ from Lemma~\ref{lem:delta} with the counting estimate of Lemma~\ref{lem:VnQ}: the first $\rho$ layers are bounded by $Q-f_i$ and the layers $\rho,\dots,y$ by Lemma~\ref{lem:VnQ}.

\begin{proof}[Proof of Theorem~\ref{thm:criterion}]
By Lemma~\ref{lem:MScount}, condition \eqref{eq:criterion-a} gives $y\leq N-1$. In \eqref{eq:delta} retain only the indices $0\leq i\leq y$, and use $(Q-f_i)^+\geq Q-f_i$ for $0\leq i\leq\rho-1$. Since $f_0=0$ and $y\geq\rho$, we obtain
\begin{equation}\label{eq:delta-general}
\Delta\geq d\bigl[\rho Q-\Phi(S)+V+n_Q\bigr]-Qa_1-R
= Q(\rho d-a_1)+d\bigl[-\Phi(S)+V+n_Q\bigr]-R,
\end{equation}
with $V$ as in Lemma~\ref{lem:VnQ}. By \eqref{eq:VnQ} and \eqref{eq:criterion-b},
\[
-\Phi(S)+V+n_Q\geq(y-\rho+1)f_1-\Phi(S)+1\geq\rho .
\]
Hence
\[
\Delta\geq Q(\rho d-a_1)+\rho d-R .
\]
By the definition of $\rho$ we have $\rho d\geq a_1$, and $R\leq a_1$. Therefore $\Delta\geq0$, and Wilf's inequality follows from Lemma~\ref{lem:delta}.

For the equivalent formulation, $y_S$ is the least integer satisfying \eqref{eq:criterion-b}. Moreover $\Phi(S)\geq(\rho-1)f_1$, so $y_S\geq2\rho-1\geq\rho$, and we may apply the first part with $y=y_S$.
\end{proof}

Theorem~\ref{thm:main} is now a matter of bounding $\Phi(S)$ and checking that $y=\rho^2-1$ is admissible. The arithmetic hypotheses enter only through Lemma~\ref{lem:t}.

\begin{proof}[Proof of Theorem~\ref{thm:main}]
Take $y=\rho^2-1$, so that
\[
\Astar(\rho)=\frac{\rho}{\rho-2}\binomtwo{y}.
\]
\emph{Condition \eqref{eq:criterion-a}.} Since $\rho=\lceil a_1/d\rceil$, we have $a_1\geq(\rho-1)d+1$ and $d\geq a_1/\rho$. Hence
\begin{equation}\label{eq:a1-d}
a_1-d\geq(\rho-2)d+1\geq\frac{\rho-2}{\rho}a_1+1\geq\binomtwo{y}+1,
\end{equation}
where the last step uses $a_1\geq\Astar(\rho)$.

\emph{Condition \eqref{eq:criterion-b}.} By hypothesis $t\ge\rho$ (if (i) or (ii) is assumed instead, this follows from Lemma~\ref{lem:t}), so Lemma~\ref{lem:general-b} applies with $b=a_2$. Writing $a_2=f_1a_1+r$ we get $\floor{ia_2/a_1}=if_1+\floor{ir/a_1}\leq if_1+i-1$, and therefore
\[
\Phi(S)+\rho-1\leq f_1\frac{\rho(\rho-1)}2+\frac{(\rho-1)(\rho-2)}2+\rho-1
=(f_1+1)\frac{\rho(\rho-1)}2 .
\]
Since $f_1\geq1$,
\[
(f_1+1)\frac{\rho(\rho-1)}2\leq f_1\rho(\rho-1)=f_1(y-\rho+1).
\]
Thus \eqref{eq:criterion-b} holds, and Theorem~\ref{thm:criterion} completes the proof.
\end{proof}

\begin{remark}\label{rem:main-special}
The proof shows that Theorem~\ref{thm:main} is the special case of Theorem~\ref{thm:criterion} in which $\Phi(S)$ is estimated through Lemma~\ref{lem:general-b}. In general, \eqref{eq:a1-d} shows that the condition $a_1\geq\frac{\rho}{\rho-2}\binomtwo{y}$ is sufficient for \eqref{eq:criterion-a}.
\end{remark}

Each corollary is obtained by feeding a different bound for $\Phi(S)$ into the definition of $y_S$.

\begin{proof}[Proof of Corollary~\ref{cor:single}]
Apply Lemma~\ref{lem:general-b} with $b=a_2=f_1a_1+r$. Since $\floor{ia_2/a_1}=if_1+\floor{ir/a_1}$, it gives
\[
\Phi(S)\leq f_1\frac{\rho(\rho-1)}2+\sigma .
\]
Hence
\[
\frac{\Phi(S)+\rho-1}{f_1}\leq\frac{\rho(\rho-1)}2+\frac{\sigma+\rho-1}{f_1},
\]
and $y_S$ is at most the integer $y$ in \eqref{eq:y-single}. Theorem~\ref{thm:criterion} (in the form with a general $y\geq y_S$, which satisfies \eqref{eq:criterion-b}, note that $\binomtwo{y}$ is increasing in $y$) gives the first statement.

For (a), use $\sigma\leq\sum_{i=1}^{\rho-1}(i-1)=\frac12(\rho-1)(\rho-2)$ and $f_1\geq1$:
\[
y\leq\rho-1+\frac{\rho(\rho-1)}2+\frac{(\rho-1)(\rho-2)}2+\rho-1=\rho^2-1 .
\]
By Lemma~\ref{lem:t}, both hypotheses of Theorem~\ref{thm:main} imply $t\geq\rho$.

For (b), $a_2>2a_1$ means $f_1\geq2$. Since $\sigma+\rho-1\le\frac12(\rho-1)(\rho-2)+(\rho-1)=\frac12\rho(\rho-1)$, we get
\[
y\leq\rho-1+\ceil{\frac{\rho(\rho-1)}2+\frac{\rho(\rho-1)}{2f_1}}\leq\rho-1+\ceil{\frac{3\rho(\rho-1)}{4}}.
\]

For (c), if $(\rho-1)r<a_1$, then $0<ir<a_1$ for $1\leq i\leq\rho-1$, so $\sigma=0$ and $a_1\nmid ja_2$ for $1\leq j<\rho$. Thus $t\geq\rho$. Since $\rho(\rho-1)/2$ is an integer, the formula for $y$ becomes $\rho-1+\rho(\rho-1)/2+\ceil{(\rho-1)/f_1}$, and the displayed upper bound follows from $f_1\geq1$.
\end{proof}

\begin{proof}[Proof of Corollary~\ref{cor:unit}]
Since $a_1/\gcdop(a_1,u)\ge\rho$, Lemma~\ref{lem:general-b} applies with $b=u$. Because $\floor{iu/a_1}\leq i\beta+i-1$, we obtain
\[
\Phi(S)+\rho-1
\leq \beta\frac{\rho(\rho-1)}2+\frac{(\rho-1)(\rho-2)}2+\rho-1
=\frac{(\beta+1)\rho(\rho-1)}2 .
\]
Now use Theorem~\ref{thm:criterion}.
\end{proof}

\begin{proof}[Proof of Corollary~\ref{cor:arho}]
Since $d\ge\rho$, the generators $a_2,\ldots,a_\rho$ exist, they are $\rho-1$ distinct nonzero Ap\'ery elements, all at most $a_\rho$. Hence $\omega_{\rho-1}\leq a_\rho$, so $f_i\leq k$ for $i\leq\rho-1$ and $\Phi(S)\leq(\rho-1)k$. Apply Theorem~\ref{thm:criterion}. If $a_\rho<2a_1$, then $k=f_1=1$, so $y=3\rho-3$. Finally, the sufficient condition in terms of $a_1$ follows from \eqref{eq:a1-d} with $y=3\rho-3$.
\end{proof}

\section*{Data availability}
The authors confirm that this manuscript has no associated data.

\section*{Competing interests}
The authors declare that they have no competing interests.

\section*{Use of AI-assisted tools}
Claude was used to discuss the mathematical developments of the paper. The ideas and directional contributions are entirely the authors' own. All results were independently verified by hand, and the authors take full responsibility for the accuracy and originality of the paper.

\end{document}